\documentclass[11pt]{article}
\usepackage[T1]{fontenc}
\usepackage[utf8]{inputenc}
\usepackage{lmodern}
\usepackage{amsmath,amssymb,amsthm,mathtools}
\usepackage[margin=2.4cm]{geometry}
\usepackage{booktabs}
\usepackage{parskip}           % no paragraph indentation
\usepackage[backref=page]{hyperref}
\hypersetup{colorlinks=true,linkcolor=blue,urlcolor=blue}

\hypersetup{hidelinks}

\usepackage{tikz}
\usetikzlibrary{arrows,calc,decorations.pathreplacing,decorations.markings,intersections,shapes.geometric,through,fit,shapes.symbols,positioning,decorations.pathmorphing}

\usepackage{braket}
\usepackage{tensor}

\newtheorem{theorem}{Theorem}[section]
\numberwithin{equation}{section}
\newtheorem{proposition}[theorem]{Proposition}
\newtheorem{lemma}[theorem]{Lemma}
\newtheorem{corollary}[theorem]{Corollary}
\newtheorem{introthm}{Theorem}            % main results in the Introduction: A, B

\theoremstyle{definition}

\newtheorem{remark}[theorem]{Remark}

\usepackage{enumerate}          % needed for \begin{enumerate}[(1)]
\newcommand{\selabel}[1]{\label{se:#1}}
\newcommand{\seref}[1]{Section~\ref{se:#1}}
\newcommand{\sselabel}[1]{\label{sse:#1}}

\def\thlabel#1{\label{th:#1}}
\def\thref#1{Theorem~\ref{th:#1}}

\newcommand{\lelabel}[1]{\label{le:#1}}
\newcommand{\leref}[1]{Lemma~\ref{le:#1}}
\newcommand{\prlabel}[1]{\label{pr:#1}}
\newcommand{\prref}[1]{Proposition~\ref{pr:#1}}
\newcommand{\colabel}[1]{\label{co:#1}}
\newcommand{\coref}[1]{Corollary~\ref{co:#1}}
\newcommand{\relabel}[1]{\label{re:#1}}

\newcommand{\eqlabel}[1]{\label{eq:#1}}
\newcommand{\equref}[1]{(\ref{eq:#1})}

\newcommand{\bZ}{\mathbb{Z}}
\newcommand{\bF}{\mathbb{F}}
\newcommand{\Dic}{{\rm Dic}}

\newcommand{\Rack}{{\mathcal R}{\rm ack}}
\newcommand{\Qnd}{{\mathcal Q}{\rm nd}}
\newcommand{\BR}{\mathcal{BR}}
\newcommand{\YB}{\mathcal{YB}}

\title{Which groups are automorphism groups of racks?}
\author{G. Militaru}
\date{}

\begin{document}
\maketitle

\begin{abstract}
Every group is the automorphism group of a graph, of a field and even of a set-theoretic solution of the quantum Yang--Baxter equation. We show that this is no longer true for racks and quandles: the quaternion group $Q_8$ is not the automorphism group of any rack and it is the smallest group with this property. In the terminology of L\'aszl\'o Babai, the categories of racks and of quandles are therefore neither universal nor finitely universal. More generally, a non-abelian group $G$ is never the automorphism group of a rack if some element $z \neq 1$ belongs to every cyclic subgroup of $G$ generated by a non-central element; this is the case, for instance, for all generalized quaternion groups and all Hamiltonian groups. We also prove that the dicyclic group $\Dic_n$ of order $4n$ is the automorphism group of a rack if and only if $n$ is odd. On the positive side, we prove that the dihedral groups, the alternating groups, and the centralizers of finite families of pairwise commuting and pairwise non-conjugate non-identity permutations of a finite set are automorphism groups of finite quandles. In particular, every finite abelian group is the automorphism group of a finite quandle.
\end{abstract}

\medskip


\vspace{.3cm}


%\tableofcontents

%%%%%%%%%%%%%%%%%%%%%%%%%%%%%%%%%%%%%%%%%%%%%%%%%%%%%%%%%%%%%%%%%%%%%%%%%%%%%
\section*{Introduction}

Which abstract groups can be realized as the full automorphism group of a structure of a prescribed kind? This old question, known as the \emph{representation problem} or \emph{abstract group problem}, goes back to K\H{o}nig \cite{Kon} and has accompanied the development of algebra and combinatorics ever since. In Babai's terminology \cite{Babai1981}, an object $\mathcal{O}$ of a category $\mathcal{C}$ \emph{represents} a group $G$ if ${\rm Aut} (\mathcal{O}) \cong G$; the category $\mathcal{C}$ is \emph{universal} if every group is represented by an object of $\mathcal{C}$, and \emph{finitely universal} if every finite group is represented by a ``finite'' object of $\mathcal{C}$ \cite[Section 4.1]{Babai1995}. The first known answer is Frucht's theorem \cite{Frucht39}: the category of graphs is finitely universal, i.e. every finite group is the automorphism group of a finite graph. Two decades later, de Groot \cite{deGroot59} and Sabidussi \cite{Sabidussi60} proved, independently, that it is also universal. Under the name of the abstract group problem, the same question is the starting point of the theory of representations of groups and categories developed in \cite{PultrTrnkova80}. For more details on this classical problem, which is still of current interest, see \cite{Babai1981, Babai1995, PultrTrnkova80} and the references therein.

Babai also pointed out that positive answers are the rule rather than the exception: even the category of fields is universal \cite[Section 4.1]{Babai1995}. The exceptions are therefore all the more interesting. The best known one concerns groups themselves: there is no group whose automorphism group is cyclic of order $3$, so the category of groups is neither universal nor finitely universal. The reason is structural: the automorphism group of a group $G$ always contains the normal subgroup ${\rm Inn} (G) \cong G / Z (G)$ of inner automorphisms, and this imposes strong restrictions on ${\rm Aut} (G)$. Another exception, of a different nature, is the category of all left non-degenerate solutions of the Frobenius--Separability equation, which is not universal either: the automorphism groups of these objects are precisely the centralizers of single maps, and not every group is of this form \cite[Theorems 2.19 and 4.2]{acm1}.

In \cite{MilAut} we addressed the representation problem for the category $\YB$ of all set-theoretic solutions of the Yang--Baxter equation, and we showed that this category is universal and finitely universal \cite[Theorem 2.18]{MilAut}. In the same spirit, the centralizer of any finite family of maps is the automorphism group of an idempotent solution of the braid equation \cite[Theorem 3.1]{MilCentr}.

In this paper we consider the same problem for the category $\Rack$ of all racks and the category $\Qnd$ of all quandles. Via the \emph{derived solutions} recalled below, $\Rack$ is a full subcategory of $\YB$; nevertheless, unlike $\YB$, neither $\Rack$ nor $\Qnd$ is universal or finitely universal.

Racks and quandles are, by now, classical objects. Their axioms are the algebraic counterparts of the Reidemeister moves of knot diagrams: Joyce \cite{Joyce82} and Matveev \cite{Matveev} associated, independently, a quandle with every knot and proved that it is an almost complete invariant of knots, while racks were developed by Fenn and Rourke \cite{FennRourke} in connection with framed links. Racks are equally important in the theory of quantum groups: the braided vector spaces arising from groups are described by racks and $2$-cocycles \cite[Theorem 4.14]{AG}, and this led Andruskiewitsch and Gra\~na to a classification of all finite simple racks \cite[Theorems 3.9 and 3.12]{AG}. Quandles have recently been proposed also as a framework for the observables of physical theories \cite{Fritz}. For more details on the theory of racks and quandles, see the monographs \cite{BES, ElhamdadiNelson} and the references therein.

In view of their role in the theory of braided vector spaces, it is not surprising that racks also provide solutions of the celebrated quantum Yang--Baxter equation in its set-theoretic form. In fact, they are a natural and very rich source of bijective non-degenerate solutions of the braid equation: for instance, they are far more numerous than the solutions arising from skew left braces, as Table~\ref{tab:racks} below shows. If $(X, \, \triangleleft)$ is a rack, then
\begin{equation*}
R \colon X \times X \to X \times X, \qquad R (x, \, y) := (y, \, x \triangleleft y)
\end{equation*}
is a bijective non-degenerate solution of the braid equation, as first observed in 1988 by Brieskorn \cite{Brieskorn} (see also \cite[Remark 6.2]{BES}), and ${\rm Aut} (X, \, R) = {\rm Aut} (X, \, \triangleleft)$.

The automorphism groups of racks and quandles have been studied intensively, but in the opposite direction to the one considered in this paper: a rack or a quandle, usually constructed from a group or a module, is given, and its automorphism group is computed. This has been done for the quandles of small order \cite{EMR, HoNelson, Macquarrie, SalixWood}, the dihedral quandles \cite{EMR}, the Alexander quandles \cite{BardakovSangare, FNT, Hou}, the conjugation and Takasaki quandles of groups \cite{BDS, BNS, Sangare}, the extensions of quandles \cite{BNS, BardakovSingh}, and the quandles with one non-trivial column \cite{Cazet}; see also \cite[Chapter 8]{BES} and the references therein. The representation problem asks the converse question:
\begin{center}
\emph{Given a group $G$, is there a rack or a quandle whose automorphism group is isomorphic to $G$?}
\end{center}
As far as we know, this question has not been considered before, and the answer turns out to be negative. As in the classical case of groups, the obstruction comes from the inner automorphisms: the inner automorphism group ${\rm Inn} (X)$ of a rack $X$ is a normal subgroup of ${\rm Aut} (X)$ \cite{Joyce82}. The proof is based on a simple observation (\leref{key}):
if $G = {\rm Aut} (X)$ and $x \in X$, then every element of $G$ which normalizes the stabilizer $G_x$ and commutes with the right translation $r_x$ belongs to $G_x \, Z (G)$. Applied to a point $x$ which is moved by a suitable central element of $G$, this gives a general obstruction (\thref{criterion}), and we obtain:

\begin{introthm}\thlabel{A}
\begin{enumerate}[(1)]
\item Let $G$ be a non-abelian group and assume that there exists $1 \neq z \in G$ such that $z \in \langle g \rangle$, for all $g \in G \setminus Z (G)$. Then $G$ is not isomorphic to the automorphism group of any rack, finite or infinite. This is the case for the groups $Q_{2^m} \times E \times A$, where $Q_{2^m}$ is a generalized quaternion group, $E$ is an elementary abelian $2$-group and $A$ is an abelian group whose elements have odd order; in particular, no Hamiltonian group is the automorphism group of a rack.
\item The dicyclic group $\Dic_n$ of order $4n$, $n \geq 2$, is isomorphic to the automorphism group of a rack if and only if $n$ is odd; in this case, $\Dic_n$ is the automorphism group of a quandle with $n + 4$ elements.
\item The quaternion group $Q_8$ is the smallest group which is not isomorphic to the automorphism group of a rack or of a quandle.
\end{enumerate}
Consequently, the categories of racks and of quandles are neither universal nor finitely universal.
\end{introthm}

\thref{A} is proved in \seref{obstruction} (\coref{zgroups}, \coref{QEA}, \coref{dicyclic} and \coref{notuniversal}) and \seref{positive} (\prref{dicyclic} and \coref{smallest}). The obstruction of \thref{A} is subtle: for instance, the groups $\Dic_6 \cong C_3 \rtimes Q_8$ and $SL (2, \, 3) \cong Q_8 \rtimes C_3$ both have order $24$ and a unique involution, but only the second one is the automorphism group of a quandle. On the positive side, we prove in \seref{positive}:

\begin{introthm}\thlabel{B}
\begin{enumerate}[(1)]
\item Let $g_1, \ldots, g_k$ be pairwise commuting and pairwise non-conjugate permutations of a set $Z$, all different from ${\rm Id}_Z$. Then the centralizer ${\rm Aut} (g_1, \ldots, g_k)$ of $g_1, \ldots, g_k$ in ${\rm Sym} (Z)$ is the automorphism group of a quandle on a set with $|Z| + k$ elements. In particular, every finite abelian group $C_{n_1} \times \cdots \times C_{n_k}$ is the automorphism group of a quandle with $k + n_1 + \cdots + n_k$ elements.
\item For any $n \geq 3$, the dihedral group $D_n$ of order $2n$ is the automorphism group of a quandle with $n + 2$ elements.
\item Every alternating group $A_n$ and every symmetric group $S_n$ is the automorphism group of a finite quandle.
\item The group $SL (2, \, 3)$ is the automorphism group of a quandle with $8$ elements.
\end{enumerate}
\end{introthm}

\thref{B} is proved in \seref{positive}: part (1) in \prref{commuting} and \coref{abelian}, part (2) in \prref{dihedral}, part (3) in \coref{alternating} and part (4) in \prref{SL23}. Part (1) is the analogue for quandles of \cite[Theorem 3.1]{MilCentr}, where the centralizer of an arbitrary finite family of maps is realized as the automorphism group of an idempotent solution of the braid equation. In view of \thref{A}, such a result cannot hold for arbitrary finite families of permutations: for instance, $Q_8$ is the centralizer in ${\rm Sym} (Q_8)$ of the left translations by two generators of $Q_8$. Part (2) should be compared with \cite[Theorem 2.1]{EMR}: the automorphism group of the dihedral quandle with $n$ elements is the affine group ${\rm Aff} (\bZ_n)$, which is isomorphic to $D_n$ only for $n \in \{3, \, 4, \, 6\}$; adding two points to the dihedral quandle we get rid of all the extra automorphisms. The quandles of part (2) and of \thref{A}(2) are obtained by adding two, respectively four, points to the dihedral quandle, the quandle of part (4) is a subquandle of a symplectic quandle, and the quandles of part (3) are conjugation quandles of groups with trivial center (\prref{conj}). We end the paper with some open questions (\seref{questions}); three of them were recently addressed by A. Saki \cite{Saki, Saki2} and H.C. Jung \cite{Jung, Jung2}.

%%%%%%%%%%%%%%%%%%%%%%%%%%%%%%%%%%%%%%%%%%%%%%%%%%%%%%%%%%%%%%%%%%%%%%%%%%%%%
\section{Preliminaries}\selabel{prel}

Given a set $X$, ${\rm Sym} (X)$ denotes the symmetric group on $X$, i.e. the group of all bijections $X \to X$, and $\tau_X \colon X \times X \to X \times X$, $\tau_X (x, \, y) := (y, \, x)$, is the flip map. For a map $R \colon X \times X \to X \times X$ we use the usual notation $R^{12} := R \times {\rm Id}_X$ and $R^{23} := {\rm Id}_X \times R$. The map $R$ is called a solution of the \emph{braid equation} if
\begin{equation}\eqlabel{braid}
R^{12} R^{23} R^{12} = R^{23} R^{12} R^{23}.
\end{equation}
A morphism of solutions $\sigma \colon (X, \, R) \to (X', \, R')$ is a map $\sigma \colon X \to X'$ such that $(\sigma \times \sigma) \circ R = R' \circ (\sigma \times \sigma)$. We denote by $\BR$ the category of all solutions of the braid equation, i.e. its objects are the pairs $(X, \, R)$ consisting of a set $X$ and a solution $R$ of the braid equation on $X$. The automorphism group ${\rm Aut} (X, \, R)$ of $(X, \, R)$ is the group of all bijections $\sigma \colon X \to X$ which are morphisms of solutions $(X, \, R) \to (X, \, R)$. A map $R$ is a solution of the braid equation if and only if $\tau_X \circ R$ is a solution of the Yang--Baxter equation, and $(X, \, R) \mapsto (X, \, \tau_X \circ R)$ is an isomorphism between $\BR$ and the category $\YB$ of all set-theoretic solutions of the Yang--Baxter equation, which preserves the automorphism groups \cite[Section 1]{MilAut}. For this reason, in what follows we shall work only with the braid equation.

Following \cite[Definition 1.1]{acm1}, the centralizer of a family $(f_i)_{i \in I}$ of maps $f_i \colon Z \to Z$ is the subgroup of ${\rm Sym} (Z)$ given by
\begin{equation*}
{\rm Aut} (f_i, \, i \in I) := \bigl\{ \beta \in {\rm Sym} (Z) \, \bigl| \, \beta \circ f_i = f_i \circ \beta, \,\, \text{for all} \,\, i \in I \bigr\}.
\end{equation*}
We use the standard notation from group theory. Let $G$ be a group. If $G$ acts on a set $X$, then $G_x$ and $G x$ denote the stabilizer and the orbit of $x \in X$; a subgroup of ${\rm Sym} (X)$ acts on $X$ in the obvious way. For a subgroup $K \leq G$ and a subset $S \subseteq G$, we denote by $N_G (K)$, $C_G (S)$ and $Z (G)$ the normalizer of $K$, the centralizer of $S$ and the center of $G$. Moreover, ${\rm core}_G (K) := \bigcap_{g \in G} g K g^{-1}$ is the core of $K$ and $\kappa_g \colon G \to G$, $\kappa_g (h) := g h g^{-1}$, is the inner automorphism of $G$ defined by $g \in G$. An involution of $G$ is an element of order $2$. As usual, $C_n$, $D_n$, $S_n$ and $A_n$ denote the cyclic group of order $n$, the dihedral group of order $2n$, the symmetric group and the alternating group of degree $n$, and $SL (2, \, 3)$ denotes the special linear group of degree $2$ over the field $\bF_3$ with three elements, i.e. the group of $2 \times 2$ matrices with entries in $\bF_3$ and determinant $1$.

\textbf{Racks and quandles.} A \emph{magma} is a set $X$ endowed with a binary operation $(x, \, y) \mapsto x \triangleleft y$. For $x \in X$ we denote by $l_x$, $r_x \colon X \to X$ the left and right translations of the magma $(X, \, \triangleleft)$, i.e.
\begin{equation*}
l_x (y) := x \triangleleft y, \qquad r_x (y) := y \triangleleft x, \qquad \text{for all} \,\, y \in X.
\end{equation*}
A morphism of magmas $\varphi \colon (X, \, \triangleleft) \to (X', \, \triangleleft')$ is a map $\varphi \colon X \to X'$ such that
\begin{equation*}
\varphi (x \triangleleft y) = \varphi (x) \triangleleft' \varphi (y), \qquad \text{for all} \,\, x, \, y \in X.
\end{equation*}
The bijective endomorphisms of a magma $(X, \, \triangleleft)$ are its automorphisms; they form a subgroup of ${\rm Sym} (X)$, denoted by ${\rm Aut} (X, \, \triangleleft)$, or simply by ${\rm Aut} (X)$. Since $\varphi (x \triangleleft y) = \varphi \bigl( r_y (x) \bigr)$ and $\varphi (x) \triangleleft \varphi (y) = r_{\varphi (y)} \bigl( \varphi (x) \bigr)$, a bijection $\varphi \colon X \to X$ is an automorphism of $(X, \, \triangleleft)$ if and only if
\begin{equation}\eqlabel{autcond}
\varphi \circ r_y \circ \varphi^{-1} = r_{\varphi (y)}, \qquad \text{for all} \,\, y \in X.
\end{equation}
The category of magmas is universal and finitely universal \cite[Remark 1.2]{MilAut}; the results of this paper show that this is no longer true for the magmas satisfying the identities which define racks or quandles.

A \emph{rack} is a magma $(X, \, \triangleleft)$ whose right translations are automorphisms of $(X, \, \triangleleft)$; that is, for any $z \in X$, the right translation $r_z$ is a bijection and
\begin{equation}\eqlabel{selfdistr}
(x \triangleleft y) \triangleleft z = (x \triangleleft z) \triangleleft (y \triangleleft z), \qquad \text{for all} \,\, x, \, y \in X.
\end{equation}
A rack $(X, \, \triangleleft)$ is called a \emph{quandle} if $x \triangleleft x = x$, for all $x \in X$, and it is called \emph{trivial} if $x \triangleleft y = x$, for all $x$, $y \in X$; the automorphism group of a trivial rack is ${\rm Sym} (X)$. Applying \equref{autcond} to the bijections $\varphi = r_z$, we obtain that a magma $(X, \, \triangleleft)$ whose right translations are bijective is a rack if and only if
\begin{equation}\eqlabel{rackaxiom}
r_z \circ r_y \circ r_z^{-1} = r_{r_z (y)}, \qquad \text{for all} \,\, y, \, z \in X.
\end{equation}
A morphism of racks is a morphism of the underlying magmas. We denote by $\Rack$ the category of racks and by $\Qnd$ its full subcategory of quandles. For a rack $(X, \, \triangleleft)$, the subgroup of ${\rm Aut} (X)$ generated by the right translations $r_z$, $z \in X$, is called the \emph{inner automorphism group} of $X$ and is denoted by ${\rm Inn} (X)$; by \equref{autcond}, ${\rm Inn} (X)$ is a normal subgroup of ${\rm Aut} (X)$. For more details on racks and quandles we refer to \cite{BES, ElhamdadiNelson}.

Let $(X, \, \triangleleft)$ be a rack. Then the map
\begin{equation}\eqlabel{derived}
R = R^{\triangleleft} \colon X \times X \to X \times X, \qquad R (x, \, y) := (y, \, x \triangleleft y),
\end{equation}
is a bijective non-degenerate \cite[Definition 1.1]{etingof} solution of the braid equation, called the \emph{derived solution} of the rack $(X, \, \triangleleft)$ \cite{Brieskorn} (see also \cite[Remark 6.2]{BES}). Let $(X', \, \triangleleft')$ be another rack and $\varphi \colon X \to X'$ a map. Since
\begin{equation*}
(\varphi \times \varphi) \bigl( R^{\triangleleft} (x, \, y) \bigr) = \bigl( \varphi (y), \, \varphi (x \triangleleft y) \bigr) \qquad \text{and} \qquad R^{\triangleleft'} \bigl( \varphi (x), \, \varphi (y) \bigr) = \bigl( \varphi (y), \, \varphi (x) \triangleleft' \varphi (y) \bigr),
\end{equation*}
$\varphi$ is a morphism of solutions $(X, \, R^{\triangleleft}) \to (X', \, R^{\triangleleft'})$ if and only if it is a morphism of racks. Hence $(X, \, \triangleleft) \mapsto (X, \, R^{\triangleleft})$ is a fully faithful functor, injective on objects,
\begin{equation}\eqlabel{embedding}
\Rack \hookrightarrow \BR,
\end{equation}
which identifies $\Rack$ with a full subcategory of $\BR$, and hence of $\YB$. In particular, for any rack $(X, \, \triangleleft)$ we have
\begin{equation}\eqlabel{autderived}
{\rm Aut} (X, \, R^{\triangleleft}) = {\rm Aut} (X, \, \triangleleft).
\end{equation}
Thus all the results below on automorphism groups of racks can be equivalently stated for the derived solutions of racks.

\begin{remark}\relabel{explicitF}
The embedding \equref{embedding} has a left adjoint $\mathcal{F} \colon \BR \to \Rack$. Its existence follows from Freyd's adjoint functor theorem, exactly as in \cite[Section 3]{ACM2}; it is the rack version of \cite[Theorem 9]{LuYZ}, \cite[Theorem 4.5]{smo_ven} and \cite[Theorem 3.20]{bai_guo}. Explicitly, for a solution $(X, \, R)$ of the braid equation, written as $R (x, \, y) = (x \cdot y, \, x \ast y)$, $\mathcal{F} (X, \, R)$ is the rack generated by the set $X$ with the relations
\begin{equation*}
x \cdot y = y \qquad \text{and} \qquad x \ast y = x \triangleleft y, \qquad \text{for all} \,\, x, \, y \in X,
\end{equation*}
i.e. the quotient of the free rack on $X$ \cite{FennRourke} by the smallest congruence containing these relations. The canonical map $\eta \colon X \to \mathcal{F} (X, \, R)$ is a morphism of solutions from $(X, \, R)$ to the derived solution of $\mathcal{F} (X, \, R)$, and it is universal: for any rack $(Y, \, \triangleleft)$ and any morphism of solutions $\theta \colon (X, \, R) \to (Y, \, R^{\triangleleft})$ there exists a unique morphism of racks $u \colon \mathcal{F} (X, \, R) \to Y$ such that $u \circ \eta = \theta$. Consequently, $\eta$ is injective if and only if $(X, \, R)$ is isomorphic to a subsolution of the derived solution of a rack. This is not always the case: for $R = {\rm Id}_{X \times X}$ we have $x \cdot y = x$, the relations give $\eta (x) = \eta (y)$, for all $x$, $y \in X$, and $\mathcal{F} (X, \, {\rm Id}_{X \times X})$ is the rack with one element.
\end{remark}

\begin{remark}\relabel{counting}
Racks and skew left braces both form varieties of algebras which produce bijective non-degenerate solutions of the braid equation, so it is natural to ask which of them produces more solutions. By the above discussion, two racks are isomorphic if and only if their derived solutions are isomorphic; hence the number of isomorphism classes of derived solutions of racks (resp. of quandles) on a set with $n$ elements is the number $r (n)$ of racks (resp. the number $q (n)$ of quandles) of order $n$ up to isomorphism. These numbers were computed for $n \leq 13$ by Vojt\v{e}chovsk\'y and Yang \cite[Tables 1 and 2]{VojtechovskyYang}\footnote{In \cite{VojtechovskyYang} racks are defined by the left self-distributive law $x \ast (y \ast z) = (x \ast y) \ast (x \ast z)$. A magma $(X, \, \triangleleft)$ is a rack in our sense if and only if $(X, \, \ast)$, with $x \ast y := y \triangleleft x$, is a rack in the sense of \cite{VojtechovskyYang}, and the two structures have the same isomorphisms.}; for $n \leq 7$ we confirmed them with an independent computer program. They are recorded in Table~\ref{tab:racks}, together with the number $s (n)$ of isomorphism classes of solutions of the braid equation on a set with $n$ elements which arise from skew left braces, i.e. which are isomorphic to the solution $R_B$ associated to a skew left brace $B$ \cite[Theorem 3.1]{GuarnieriVendramin}. For $n \leq 6$, the numbers $s (n)$ were computed in \cite[Tables 3 and 5]{MilBIP}, where the corresponding Yang--Baxter solutions $\tau_X \circ R_B$ are counted, and $s (7) = 1$, since there is only one skew left brace of order $7$ up to isomorphism \cite[Table 5.1]{GuarnieriVendramin}.

\begin{table}[ht]
\centering
\begin{tabular}{lccccccc}
\toprule
$n$ & $1$ & $2$ & $3$ & $4$ & $5$ & $6$ & $7$ \\
\midrule
derived solutions of racks, $r (n)$ & $1$ & $2$ & $6$ & $19$ & $74$ & $353$ & $2080$ \\
derived solutions of quandles, $q (n)$ & $1$ & $1$ & $3$ & $7$ & $22$ & $73$ & $298$ \\
solutions arising from skew left braces, $s (n)$ & $1$ & $1$ & $1$ & $2$ & $1$ & $6$ & $1$ \\
\bottomrule
\end{tabular}
\caption{Isomorphism classes of solutions of the braid equation on a set with $n$ elements: derived solutions of racks and of quandles, and solutions arising from skew left braces.}
\label{tab:racks}
\end{table}

Thus the derived solutions of racks are much more numerous than the solutions arising from skew left braces: for instance, for $n = 7$ there are $2080$ isomorphism classes of derived solutions of racks, and only one isomorphism class of solutions arising from skew left braces.
\end{remark}

\textbf{Dicyclic groups.} For $n \geq 2$, the \emph{dicyclic group} of order $4n$, also called the binary dihedral group, is the group given by generators and relations
\begin{equation*}
\Dic_n := \langle a, \, b \, | \, a^{2n} = 1, \,\, b^2 = a^n, \,\, b a b^{-1} = a^{-1} \rangle ,
\end{equation*}
see \cite{Roman}. For $n = 2^{m-2}$, with $m \geq 3$, $\Dic_n$ is the \emph{generalized quaternion group} $Q_{2^m}$ of order $2^m$ \cite{Conrad}; in particular, $\Dic_2 = Q_8$ is the quaternion group. The group $\Dic_n$ has $4n$ elements, the subgroup $\langle a \rangle$ is cyclic of order $2n$, and every element of $\Dic_n$ can be written uniquely as $a^k$ or $a^k b$, with $0 \leq k < 2n$ \cite[Proposition 1.1]{BCHMST}; that is, $\Dic_n = \langle a \rangle \sqcup \langle a \rangle b$. The relation $b a b^{-1} = a^{-1}$ gives $b a^k = a^{-k} b$, for all $k \in \bZ$. The following elementary properties of the dicyclic groups are well known; see, for instance, \cite[Section 1]{BCHMST}, where the center of $\Dic_n$ and the orders of its elements are computed. Since they will be used several times, we include a short proof for the reader's convenience.

\begin{lemma}\lelabel{dicyclic}
Let $G := \Dic_n$, $n \geq 2$, and $z := a^n$. Then:
\begin{enumerate}[(1)]
\item every element $g \in G \setminus \langle a \rangle$ has order $4$, $g^2 = z$, and $g$ acts on $\langle a \rangle$ by inversion, i.e. $g \, a^k \, g^{-1} = a^{-k}$, for all $k \in \bZ$;
\item $z$ is the unique involution of $G$, and $Z (G) = \langle z \rangle$;
\item every subgroup of $\langle a \rangle$ is a normal subgroup of $G$.
\end{enumerate}
\end{lemma}

\begin{proof}
(1) Let $g = a^j b$. Using $b a^k = a^{-k} b$ and $b^2 = a^n = z$, we obtain
\begin{equation*}
g \, a^k \, g^{-1} = a^j \, (b \, a^k \, b^{-1}) \, a^{-j} = a^{-k} \qquad \text{and} \qquad g^2 = a^j \, (b \, a^j \, b^{-1}) \, b^2 = z.
\end{equation*}
As $z$ has order $2$, $g$ has order $4$.

(2) The cyclic group $\langle a \rangle$ of order $2n$ has a unique involution, namely $z = a^n$, and by (1) the elements of $G \setminus \langle a \rangle$ are not involutions. An element $a^k$ is central if and only if it commutes with $b$, i.e. $a^{-k} = a^k$, i.e. $a^k \in \langle z \rangle$. By (1), no element $g \in G \setminus \langle a \rangle$ is central, since $g a g^{-1} = a^{-1} \neq a$, as $n \geq 2$. Hence $Z (G) = \langle z \rangle$.

(3) By (1), $g \langle a^k \rangle g^{-1} = \langle a^{-k} \rangle = \langle a^k \rangle$, for all $g \in G \setminus \langle a \rangle$, and the conclusion follows, since $\langle a \rangle$ is abelian.
\end{proof}

%%%%%%%%%%%%%%%%%%%%%%%%%%%%%%%%%%%%%%%%%%%%%%%%%%%%%%%%%%%%%%%%%%%%%%%%%%%%%
\section{Racks and quandles are not universal}\selabel{obstruction}

In this section we prove a general obstruction for a group to be the automorphism group of a rack (\thref{criterion}), and we apply it to the Hamiltonian groups and to the dicyclic groups. Throughout, for a rack $(X, \, \triangleleft)$, the group $G := {\rm Aut} (X) \leq {\rm Sym} (X)$ acts on $X$ in the natural way, i.e. $\varphi \cdot x := \varphi (x)$, for all $\varphi \in G$ and $x \in X$; thus, the stabilizer and the orbit of $x \in X$ are
\begin{equation*}
G_x = \{ \varphi \in G \, | \, \varphi (x) = x \} \qquad \text{and} \qquad G x = \{ \varphi (x) \, | \, \varphi \in G \}.
\end{equation*}
The key ingredient is the following lemma: if $G = {\rm Aut} (X)$, then the elements of $G$ which normalize the stabilizer of a point $x \in X$ and commute with the right translation $r_x$ are central, up to an element of the stabilizer.

\begin{lemma}\lelabel{key}
Let $(X, \, \triangleleft)$ be a rack, $G := {\rm Aut} (X)$ and $x \in X$. Then:
\begin{enumerate}[(1)]
\item $r_x \in C_G (G_x)$, i.e. the right translation $r_x$ commutes with all elements of the stabilizer $G_x$;
\item for any $m \in N_G (G_x) \cap C_G (r_x)$ there exists $\zeta \in Z (G)$ such that $m \in \zeta \, G_x$ and $\zeta (y) = y$, for all $y \in X \setminus G x$. In particular,
\begin{equation}\eqlabel{key}
N_G (G_x) \cap C_G (r_x) \subseteq G_x \, Z (G).
\end{equation}
\end{enumerate}
\end{lemma}

\begin{proof}
(1) By the definition of a rack, $r_x \in G$. If $\varphi \in G_x$, then \equref{autcond} gives $\varphi \circ r_x \circ \varphi^{-1} = r_{\varphi (x)} = r_x$.

(2) Let $m \in N_G (G_x) \cap C_G (r_x)$ and let $O := G x$ be the orbit of $x$. We define $\psi \colon X \to X$ by
\begin{equation*}
\psi \bigl( \varphi (x) \bigr) := \varphi \bigl( m (x) \bigr), \,\, \text{for all} \,\, \varphi \in G, \qquad \text{and} \qquad \psi (y) := y, \,\, \text{for all} \,\, y \in X \setminus O.
\end{equation*}
The map $\psi$ is well defined: if $\varphi (x) = \varphi' (x)$, with $\varphi$, $\varphi' \in G$, then $\varphi^{-1} \varphi' \in G_x$, hence $m^{-1} \varphi^{-1} \varphi' m \in G_x$, since $m$ normalizes $G_x$; that is, $\varphi \bigl( m (x) \bigr) = \varphi' \bigl( m (x) \bigr)$. The same construction, applied to $m^{-1} \in N_G (G_x) \cap C_G (r_x)$, gives the inverse of $\psi$; thus $\psi \in {\rm Sym} (X)$. Moreover, $\psi$ commutes with all elements of $G$: for $g$, $\varphi \in G$ we have
\begin{equation*}
\psi \bigl( g \varphi (x) \bigr) = g \varphi \bigl( m (x) \bigr) = g \bigl( \psi (\varphi (x)) \bigr),
\end{equation*}
and $\psi$ is the identity on $X \setminus O$, which is a $G$-invariant subset of $X$.

We prove now that $\psi$ is an automorphism of $(X, \, \triangleleft)$, i.e. that $\psi$ satisfies \equref{autcond}. Let $y \in X$. Since $r_y \in G$ commutes with $\psi$, we have $\psi \circ r_y \circ \psi^{-1} = r_y$, so we have to show that $r_{\psi (y)} = r_y$. This is obvious for $y \in X \setminus O$. For $y = \varphi (x) \in O$, we apply \equref{autcond} to the automorphisms $\varphi m$ and $\varphi$, and we use that $m$ commutes with $r_x$:
\begin{equation*}
r_{\psi (\varphi (x))} = r_{\varphi m (x)} = (\varphi m) \circ r_x \circ (\varphi m)^{-1} = \varphi \circ r_x \circ \varphi^{-1} = r_{\varphi (x)}.
\end{equation*}
Thus $\psi \in G$ and, since $\psi$ commutes with all elements of $G$, we obtain that $\zeta := \psi \in Z (G)$. By construction, $\zeta$ is the identity on $X \setminus G x$ and $\zeta (x) = m (x)$, i.e. $\zeta^{-1} m \in G_x$. Hence $m \in \zeta \, G_x \subseteq G_x \, Z (G)$, which proves \equref{key}.
\end{proof}

We can now prove the main result of this section.

\begin{theorem}\thlabel{criterion}
Let $G$ be a group and $1 \neq z \in Z (G)$ such that, for every subgroup $K \leq G$ with $z \notin K$ and every $c \in C_G (K)$, we have
\begin{equation}\eqlabel{criterion}
N_G (K) \cap C_G (c) \not\subseteq K \, Z (G).
\end{equation}
Then there is no rack $(X, \, \triangleleft)$ such that ${\rm Aut} (X) \cong G$.
\end{theorem}

\begin{proof}
Assume that $(X, \, \triangleleft)$ is a rack such that ${\rm Aut} (X) \cong G$; we identify $G = {\rm Aut} (X) \leq {\rm Sym} (X)$. Since $z \neq {\rm Id}_X$, there exists $x \in X$ such that $z (x) \neq x$, i.e. $z \notin K := G_x$. By \leref{key}(1), $c := r_x \in C_G (K)$, and by \leref{key}(2), $N_G (K) \cap C_G (c) \subseteq K \, Z (G)$. This contradicts \equref{criterion}.
\end{proof}

The hypothesis of \thref{criterion} can be easily checked in many cases. The first one is the following:

\begin{corollary}\colabel{zgroups}
Let $G$ be a non-abelian group and assume that there exists $1 \neq z \in G$ such that $z \in \langle g \rangle$, for all $g \in G \setminus Z (G)$. Then $G$ is not isomorphic to the automorphism group of any rack.
\end{corollary}

\begin{proof}
The element $z$ commutes with all $g \in G \setminus Z (G)$, since $z \in \langle g \rangle$, and with all central elements; hence $z \in Z (G)$. Let $K \leq G$ be a subgroup with $z \notin K$, and let $c \in C_G (K)$. By assumption, $K$ contains no element of $G \setminus Z (G)$, i.e. $K \subseteq Z (G)$; hence $N_G (K) = G$ and $K \, Z (G) = Z (G)$. Assume that \equref{criterion} does not hold. Then
\begin{equation*}
C_G (c) = N_G (K) \cap C_G (c) \subseteq Z (G).
\end{equation*}
In particular, $c \in Z (G)$, hence $G = C_G (c) \subseteq Z (G)$, i.e. $G$ is abelian, a contradiction. Thus \equref{criterion} holds, and the conclusion follows from \thref{criterion}.
\end{proof}

Recall that a \emph{Hamiltonian group} is a non-abelian group all of whose subgroups are normal. By the theorem of Dedekind--Baer \cite[Theorem 5.3.7]{DJSR}, the Hamiltonian groups are precisely the groups
$Q_8 \times E \times A$, where $E$ is an elementary abelian $2$-group (i.e. $x^2 = 1$, for all $x \in E$) and $A$ is an abelian group all of whose elements have odd order.

\begin{corollary}\colabel{QEA}
Let $m \geq 3$, let $E$ be an elementary abelian $2$-group and $A$ an abelian group all of whose elements have odd order ($E$ and $A$ can be infinite). Then the group $Q_{2^m} \times E \times A$ is not isomorphic to the automorphism group of any rack. In particular, no Hamiltonian group is isomorphic to the automorphism group of a rack.
\end{corollary}

\begin{proof}
Let $Q := Q_{2^m} = \Dic_{2^{m-2}}$ and $G := Q \times E \times A$. By \leref{dicyclic}(2), $Q$ has a unique involution $z_0$ and $Z (Q) = \langle z_0 \rangle$; hence $Z (G) = \langle z_0 \rangle \times E \times A$. We show that $z := (z_0, \, 1, \, 1)$ satisfies the hypothesis of \coref{zgroups}. Let $g = (q, \, e, \, t) \in G \setminus Z (G)$, i.e. $q \notin \langle z_0 \rangle$. Then $q$ is neither trivial nor an involution, so its order is $2^s$, with $s \geq 2$, and $q^{2^{s-1}} = z_0$, since $z_0$ is the unique involution of $Q$. Let $o$ be the order of $t$, which is odd. Since $e^2 = 1$, $t^o = 1$ and $2^{s-1}$ is even, we obtain
\begin{equation*}
g^{o \, 2^{s-1}} = \bigl( z_0^o, \, e^{o \, 2^{s-1}}, \, t^{o \, 2^{s-1}} \bigr) = (z_0, \, 1, \, 1) = z.
\end{equation*}
Thus $z \in \langle g \rangle$, for all $g \in G \setminus Z (G)$, and the conclusion follows from \coref{zgroups}. The last statement follows from the theorem of Dedekind and Baer recalled above.
\end{proof}

If $n$ is even but not a power of $2$, then the dicyclic group $\Dic_n$ does not satisfy the hypothesis of \coref{zgroups}: if $d > 1$ is the largest odd divisor of $n$, then $a^{2n/d}$ is a non-central element of odd order $d$, and the cyclic subgroup that it generates does not contain the involution $z = a^n$. Nevertheless, \thref{criterion} can still be applied.

\begin{corollary}\colabel{dicyclic}
Let $n \geq 2$ be an even integer. Then the dicyclic group $\Dic_n$ is not isomorphic to the automorphism group of any rack.
\end{corollary}

\begin{proof}
Let $G := \Dic_n$ and $z := a^n$; by \leref{dicyclic}(2), $z$ is the unique involution of $G$ and $Z (G) = \langle z \rangle$. Let $K \leq G$ be a subgroup with $z \notin K$, and let $c \in C_G (K)$. Then $K$ contains no involution, so it has odd order; by \leref{dicyclic}(1), $K \subseteq \langle a \rangle$, hence $K$ is a normal subgroup of $G$, by \leref{dicyclic}(3). Thus
\begin{equation*}
N_G (K) \cap C_G (c) = C_G (c),
\end{equation*}
while $K \, Z (G) = K \times \langle z \rangle$ has order $2 |K|$, with $|K|$ odd, and therefore contains no element of order $4$. On the other hand, $C_G (c)$ contains an element of order $4$. Indeed, if $c \notin \langle a \rangle$, then $c$ itself has order $4$, by \leref{dicyclic}(1); if $c \in \langle a \rangle$, then $C_G (c)$ contains the cyclic group $\langle a \rangle$, whose order $2n$ is divisible by $4$, as $n$ is even. Hence \equref{criterion} holds, and the conclusion follows from \thref{criterion}.
\end{proof}

In the terminology of Babai recalled in the Introduction, we obtain:

\begin{corollary}\colabel{notuniversal}
The category of racks and the category of quandles are neither universal nor finitely universal: the quaternion group $Q_8$ is not represented by any rack, finite or infinite. The same holds for the class of derived solutions $R (x, \, y) = (y, \, x \triangleleft y)$ of racks, regarded as a class of solutions of the braid equation.
\end{corollary}

\begin{proof}
By \coref{dicyclic}, applied for $n = 2$, the group $\Dic_2 = Q_8$ is not isomorphic to ${\rm Aut} (X)$, for any rack $(X, \, \triangleleft)$; in particular, for any quandle. The last statement follows from \equref{autderived}.
\end{proof}

%%%%%%%%%%%%%%%%%%%%%%%%%%%%%%%%%%%%%%%%%%%%%%%%%%%%%%%%%%%%%%%%%%%%%%%%%%%%%
\section{Groups which are automorphism groups of quandles}\selabel{positive}

In this section we show that several classical families of groups are automorphism groups of quandles: the centralizers of commuting families of permutations, in particular all finite abelian groups, the dihedral groups, the dicyclic groups $\Dic_n$ with $n$ odd and the group $SL (2, \, 3)$, and the alternating groups.

\subsection*{Centralizers of commuting families of permutations}\sselabel{commuting}
The next result is the analogue for quandles of \cite[Theorem 3.1]{MilCentr}. For $k = 1$, $Y = \{0\}$ and $Z = \{1, \ldots, n\}$, the quandle $(X, \, \triangleleft)$ below is the quandle $P_n^{\sigma}$ with one non-trivial column of Cazet \cite{Cazet}, with $\sigma = g_1$, and \prref{commuting} recovers \cite[Theorem 3.4]{Cazet}.

\begin{proposition}\prlabel{commuting}
Let $Z$ be a set, $Y = \{y_1, \ldots, y_k\}$ a set with $k \geq 1$ elements disjoint from $Z$, and $g_1, \ldots, g_k \in {\rm Sym} (Z) \setminus \{ {\rm Id}_Z \}$ pairwise commuting permutations. On $X := Y \sqcup Z$ we define the binary operation
\begin{equation*}
x \triangleleft y_i := \begin{cases} x, & \text{if} \,\,\, x \in Y,\\ g_i (x), & \text{if} \,\,\, x \in Z, \end{cases} \qquad \qquad x \triangleleft z := x, \,\, \text{for all} \,\, x \in X, \, z \in Z;
\end{equation*}
that is, the right translations are
\begin{equation*}
r_{y_i} = {\rm Id}_Y \sqcup g_i, \qquad r_z = {\rm Id}_X, \qquad \text{for all} \,\, i = 1, \ldots, k \,\, \text{and} \,\, z \in Z,
\end{equation*}
where $\alpha \sqcup \beta$ denotes the bijection of $X = Y \sqcup Z$ which is equal to $\alpha \in {\rm Sym} (Y)$ on $Y$ and to $\beta \in {\rm Sym} (Z)$ on $Z$. Then $(X, \, \triangleleft)$ is a quandle, and the map
\begin{equation*}
\begin{split}
& H_g := \Bigl\{ (\alpha, \, \beta) \in {\rm Sym} (Y) \times {\rm Sym} (Z) \, \bigl| \, \beta \circ g_i \circ \beta^{-1} = g_j \,\, \text{whenever} \,\, \alpha (y_i) = y_j \Bigr\} \to {\rm Aut} (X),\\
& (\alpha, \, \beta) \mapsto \alpha \sqcup \beta,
\end{split}
\end{equation*}
is an isomorphism of groups. If, moreover, $g_1, \ldots, g_k$ are pairwise non-conjugate in ${\rm Sym} (Z)$, then
\begin{equation*}
{\rm Aut} (X) = \bigl\{ {\rm Id}_Y \sqcup \beta \, \bigl| \, \beta \in {\rm Aut} (g_1, \ldots, g_k) \bigr\} \cong {\rm Aut} (g_1, \ldots, g_k).
\end{equation*}
\end{proposition}

\begin{proof}
All the right translations are bijections, and $r_x (x) = x$, for all $x \in X$. We check \equref{rackaxiom}, i.e. $r_u \circ r_y \circ r_u^{-1} = r_{r_u (y)}$, for all $u$, $y \in X$:
\begin{itemize}
\item if $u \in Z$, then $r_u = {\rm Id}_X$, and both sides are equal to $r_y$;
\item if $u = y_i$ and $y = y_j$, then $r_{y_i} (y_j) = y_j$ and, since $g_i$ and $g_j$ commute,
\begin{equation*}
r_{y_i} \circ r_{y_j} \circ r_{y_i}^{-1} = {\rm Id}_Y \sqcup g_i \, g_j \, g_i^{-1} = {\rm Id}_Y \sqcup g_j = r_{y_j};
\end{equation*}
\item if $u = y_i$ and $y \in Z$, then $r_{y_i} (y) = g_i (y) \in Z$, and both sides are equal to ${\rm Id}_X$.
\end{itemize}
Thus $(X, \, \triangleleft)$ is a quandle.

Since $g_i \neq {\rm Id}_Z$, for all $i$, we have
\begin{equation*}
Z = \{ x \in X \, | \, r_x = {\rm Id}_X \}.
\end{equation*}
Let $\varphi \in {\rm Aut} (X)$. By \equref{autcond}, $r_{\varphi (x)} = \varphi \circ r_x \circ \varphi^{-1}$; hence $r_x = {\rm Id}_X$ if and only if $r_{\varphi (x)} = {\rm Id}_X$, and therefore $\varphi (Z) = Z$ and $\varphi (Y) = Y$. Thus any automorphism of $X$ is of the form $\varphi = \alpha \sqcup \beta$, for some $\alpha \in {\rm Sym} (Y)$ and $\beta \in {\rm Sym} (Z)$. For such a bijection $\varphi$, the condition \equref{autcond} is trivially satisfied for $y \in Z$, while for $y = y_i$, with $\alpha (y_i) = y_j$, it becomes
\begin{equation*}
{\rm Id}_Y \sqcup \beta \, g_i \, \beta^{-1} = {\rm Id}_Y \sqcup g_j.
\end{equation*}
Hence $\alpha \sqcup \beta \in {\rm Aut} (X)$ if and only if $(\alpha, \, \beta) \in H_g$. Since $(\alpha, \, \beta) \mapsto \alpha \sqcup \beta$ is an injective morphism of groups ${\rm Sym} (Y) \times {\rm Sym} (Z) \to {\rm Sym} (X)$, this proves the first statement.

If $g_1, \ldots, g_k$ are pairwise non-conjugate, then $\beta \, g_i \, \beta^{-1} = g_j$ implies $i = j$. Hence $(\alpha, \, \beta) \in H_g$ if and only if $\alpha = {\rm Id}_Y$ and $\beta \in {\rm Aut} (g_1, \ldots, g_k)$, and the proof is finished.
\end{proof}

\begin{corollary}\colabel{abelian}
Let $n_1, \ldots, n_k \geq 2$. Then the abelian group $C_{n_1} \times \cdots \times C_{n_k}$ is isomorphic to the automorphism group of a quandle with $k + n_1 + \cdots + n_k$ elements. In particular, every finite abelian group is isomorphic to the automorphism group of a finite quandle.
\end{corollary}

\begin{proof}
Let $Z := O_1 \sqcup \cdots \sqcup O_k$, with $|O_j| = n_j$, let $c_j \in {\rm Sym} (Z)$ be a cycle of length $n_j$ with support $O_j$, and let
\begin{equation*}
g_i := c_1 \, c_2 \cdots c_i, \qquad \text{for all} \,\, i = 1, \ldots, k.
\end{equation*}
The cycles $c_j$ have disjoint supports, so the permutations $g_i$ commute pairwise. They are pairwise non-conjugate, since $g_i$ moves exactly $n_1 + \cdots + n_i$ points. As $g_1, \ldots, g_k$ and $c_1, \ldots, c_k$ generate the same subgroup of ${\rm Sym} (Z)$, we have
\begin{equation*}
{\rm Aut} (g_1, \ldots, g_k) = {\rm Aut} (c_1, \ldots, c_k).
\end{equation*}
Let $\beta \in {\rm Aut} (c_1, \ldots, c_k)$. Since $\beta$ commutes with $c_j$, it maps the support $O_j$ of $c_j$ onto itself, and its restriction to $O_j$ commutes with the $n_j$-cycle $c_{j|O_j}$; hence $\beta_{|O_j}$ is a power of $c_{j|O_j}$. Conversely, every product of powers of the cycles $c_j$ commutes with all of them. Therefore
\begin{equation*}
{\rm Aut} (c_1, \ldots, c_k) = \langle c_1 \rangle \times \cdots \times \langle c_k \rangle \cong C_{n_1} \times \cdots \times C_{n_k},
\end{equation*}
and the conclusion follows from \prref{commuting}. Finally, the trivial group is the automorphism group of the quandle with one element.
\end{proof}

\begin{corollary}\colabel{smallest}
The quaternion group $Q_8$ is the smallest group which is not isomorphic to the automorphism group of a rack or of a quandle.
\end{corollary}

\begin{proof}
By \coref{notuniversal}, $Q_8$ is not the automorphism group of a rack. The groups of order at most $8$, other than $Q_8$, are the abelian ones, the symmetric group $S_3$ and the dihedral group $D_4$. The abelian groups are covered by \coref{abelian}, and $S_3$ is the automorphism group of the trivial quandle with $3$ elements. Finally, applying \prref{commuting} for $k = 1$, $Z = \{1, \, 2, \, 3, \, 4\}$ and $g_1 = (1 \,\, 2)(3 \,\, 4)$, we obtain a quandle with $5$ elements whose automorphism group is isomorphic to the centralizer of $(1 \,\, 2)(3 \,\, 4)$ in $S_4$, i.e. to $D_4$ \cite[Example 2.7]{MilAut}.
\end{proof}

\subsection*{Dihedral groups, dicyclic groups and \texorpdfstring{$SL (2, \, 3)$}{SL(2,3)}}\sselabel{dihedral}
For $n \geq 3$, let $R_n$ be the dihedral quandle, i.e. the set $\bZ_n$ with the operation $j \triangleleft k := 2k - j$. By \cite[Theorem 2.1]{EMR}, ${\rm Aut} (R_n)$ is isomorphic to the affine group ${\rm Aff} (\bZ_n) = \bZ_n \rtimes \bZ_n^{\times}$, which is isomorphic to $D_n$ if and only if $n \in \{3, \, 4, \, 6\}$. Adding two points to $R_n$, we obtain a quandle whose automorphism group is $D_n$, for all $n \geq 3$.

\begin{proposition}\prlabel{dihedral}
Let $n \geq 3$ and $X := \bZ_n \sqcup P$, where $P := \{p_1, \, p_{-1}\}$. For all $j$, $k \in \bZ_n$ and $\varepsilon$, $\delta \in \{1, \, -1\}$ we define
\begin{equation*}
j \triangleleft k := 2k - j, \qquad p_\varepsilon \triangleleft k := p_{-\varepsilon}, \qquad j \triangleleft p_\varepsilon := j + \varepsilon, \qquad p_\varepsilon \triangleleft p_\delta := p_\varepsilon.
\end{equation*}
Then $(X, \, \triangleleft)$ is a quandle with $n + 2$ elements and ${\rm Aut} (X) = {\rm Inn} (X) \cong D_n$.
\end{proposition}

\begin{proof}
Let $t$, $s_k \in {\rm Sym} (\bZ_n)$ be given by $t (j) := j + 1$ and $s_k (j) := 2k - j$, for all $j$, $k \in \bZ_n$, and let $\tau$ be the transposition of $P$. Then the right translations of $(X, \, \triangleleft)$ are
\begin{equation*}
r_k = s_k \sqcup \tau \qquad \text{and} \qquad r_{p_\varepsilon} = t^{\varepsilon} \sqcup {\rm Id}_P, \qquad \text{for all} \,\, k \in \bZ_n, \,\, \varepsilon \in \{1, \, -1\},
\end{equation*}
where, as in \prref{commuting}, $\alpha \sqcup \beta$ denotes the bijection of $X = \bZ_n \sqcup P$ which is equal to $\alpha$ on $\bZ_n$ and to $\beta$ on $P$. They are all bijections, and $r_x (x) = x$, for all $x \in X$. A straightforward computation shows that, for all $k$, $l \in \bZ_n$,
\begin{equation}\eqlabel{dihedralrel}
s_k \, s_l \, s_k^{-1} = s_{2k - l}, \qquad s_k \, t \, s_k^{-1} = t^{-1}, \qquad t \, s_k \, t^{-1} = s_{k + 1}.
\end{equation}
We check \equref{rackaxiom}, i.e. $r_u \circ r_y \circ r_u^{-1} = r_{r_u (y)}$, for all $u$, $y \in X$. Let $k$, $l \in \bZ_n$ and $\varepsilon$, $\delta \in \{1, \, -1\}$. Using \equref{dihedralrel}, we obtain:
\begin{itemize}
\item $r_k \circ r_l \circ r_k^{-1} = s_{2k - l} \sqcup \tau = r_{2k - l} = r_{r_k (l)}$;
\item $r_k \circ r_{p_\varepsilon} \circ r_k^{-1} = t^{-\varepsilon} \sqcup {\rm Id}_P = r_{p_{-\varepsilon}} = r_{r_k (p_\varepsilon)}$;
\item $r_{p_\varepsilon} \circ r_k \circ r_{p_\varepsilon}^{-1} = s_{k + \varepsilon} \sqcup \tau = r_{k + \varepsilon} = r_{r_{p_\varepsilon} (k)}$;
\item $r_{p_\varepsilon} \circ r_{p_\delta} \circ r_{p_\varepsilon}^{-1} = t^{\delta} \sqcup {\rm Id}_P = r_{p_\delta} = r_{r_{p_\varepsilon} (p_\delta)}$.
\end{itemize}
Thus $(X, \, \triangleleft)$ is a quandle with $n + 2$ elements.

For $c \in \bZ_n$ and $\varepsilon \in \{1, \, -1\}$, let $\varphi_{c, \varepsilon} \in {\rm Sym} (X)$ be given by
\begin{equation*}
\varphi_{c, \varepsilon} (j) := c + \varepsilon j, \qquad \varphi_{c, \varepsilon} (p_\delta) := p_{\varepsilon \delta}, \qquad \text{for all} \,\, j \in \bZ_n, \,\, \delta \in \{1, \, -1\}.
\end{equation*}
Then $\varphi_{c, 1} = r_{p_1}^c$ and $\varphi_{c, -1} = r_{p_1}^c \circ r_0$; hence $\varphi_{c, \varepsilon} \in {\rm Inn} (X) \subseteq {\rm Aut} (X)$, for all $c$ and $\varepsilon$. Since
\begin{equation*}
\varphi_{c, \varepsilon} \circ \varphi_{c', \varepsilon'} = \varphi_{c + \varepsilon c', \, \varepsilon \varepsilon'},
\end{equation*}
the $2n$ bijections $\varphi_{c, \varepsilon}$ form a subgroup of ${\rm Sym} (X)$, which is isomorphic to $D_n$: by restriction to $\bZ_n$, it is identified with the group of the maps $j \mapsto c \pm j$, i.e. with the group of symmetries of a regular $n$-gon whose vertices are labelled by $\bZ_n$.

Conversely, let $\varphi \in {\rm Aut} (X)$. By \equref{autcond}, $r_{\varphi (x)} = \varphi \circ r_x \circ \varphi^{-1}$, so $r_x$ and $r_{\varphi (x)}$ have the same order, for all $x \in X$. Since $r_k$ has order $2$, for all $k \in \bZ_n$, while $r_{p_1}$ and $r_{p_{-1}}$ have order $n \geq 3$, we obtain $\varphi (P) = P$ and $\varphi (\bZ_n) = \bZ_n$. Let $\beta$ be the restriction of $\varphi$ to $\bZ_n$, and let $\varepsilon \in \{1, \, -1\}$ be such that $\varphi (p_1) = p_\varepsilon$; then $\varphi (p_{-1}) = p_{-\varepsilon}$. Restricting to $\bZ_n$ the condition \equref{autcond}, written for $y = p_1$, we obtain $\beta \circ t \circ \beta^{-1} = t^{\varepsilon}$, i.e.
\begin{equation*}
\beta (j + 1) = \beta (j) + \varepsilon, \qquad \text{for all} \,\, j \in \bZ_n.
\end{equation*}
By induction, $\beta (j) = c + \varepsilon j$, where $c := \beta (0)$; hence $\varphi = \varphi_{c, \varepsilon}$. Therefore
\begin{equation*}
{\rm Aut} (X) = \bigl\{ \varphi_{c, \varepsilon} \, \bigl| \, c \in \bZ_n, \, \varepsilon \in \{1, \, -1\} \bigr\} = {\rm Inn} (X) \cong D_n,
\end{equation*}
and the proof is finished.
\end{proof}

Like $Q_8$, the dicyclic groups have a unique involution. By \coref{dicyclic}, $\Dic_n$ is not the automorphism group of a rack if $n$ is even. We show now that the situation is completely different if $n$ is odd; for instance, for $n = 3$ we obtain a quandle with $7$ elements whose automorphism group is the dicyclic group $\Dic_3$ of order $12$.

\begin{proposition}\prlabel{dicyclic}
Let $n \geq 3$ be an odd integer and $X := \bZ_n \sqcup W$, where $W := \{w_l \, | \, l \in \bZ_4\}$. For all $j$, $k \in \bZ_n$ and $l$, $m \in \bZ_4$ we define
\begin{equation*}
j \triangleleft k := 2k - j, \qquad w_l \triangleleft k := w_{l + 1}, \qquad j \triangleleft w_l := j + 2 (-1)^l, \qquad w_l \triangleleft w_m := w_l.
\end{equation*}
Then $(X, \, \triangleleft)$ is a quandle with $n + 4$ elements and ${\rm Aut} (X) = {\rm Inn} (X) \cong \Dic_n$. In particular, for $n \geq 2$, the dicyclic group $\Dic_n$ is isomorphic to the automorphism group of a rack if and only if $n$ is odd.
\end{proposition}

\begin{proof}
Let $t$, $s_k \in {\rm Sym} (\bZ_n)$ be as in the proof of \prref{dihedral}, and let $\sigma \in {\rm Sym} (W)$ be the $4$-cycle $\sigma (w_l) := w_{l + 1}$. Then the right translations of $(X, \, \triangleleft)$ are
\begin{equation*}
r_k = s_k \sqcup \sigma \qquad \text{and} \qquad r_{w_l} = t^{2 (-1)^l} \sqcup {\rm Id}_W, \qquad \text{for all} \,\, k \in \bZ_n, \,\, l \in \bZ_4.
\end{equation*}
They are all bijections, and $r_x (x) = x$, for all $x \in X$. Let $j$, $k \in \bZ_n$ and $l$, $m \in \bZ_4$. Using \equref{dihedralrel}, we obtain:
\begin{itemize}
\item $r_k \circ r_j \circ r_k^{-1} = s_{2k - j} \sqcup \sigma = r_{2k - j} = r_{r_k (j)}$;
\item $r_k \circ r_{w_l} \circ r_k^{-1} = t^{- 2 (-1)^l} \sqcup {\rm Id}_W = r_{w_{l + 1}} = r_{r_k (w_l)}$;
\item $r_{w_l} \circ r_k \circ r_{w_l}^{-1} = s_{k + 2 (-1)^l} \sqcup \sigma = r_{k + 2 (-1)^l} = r_{r_{w_l} (k)}$;
\item $r_{w_l} \circ r_{w_m} \circ r_{w_l}^{-1} = r_{w_m} = r_{r_{w_l} (w_m)}$.
\end{itemize}
Thus $(X, \, \triangleleft)$ is a quandle with $n + 4$ elements, by \equref{rackaxiom}.

For $c \in \bZ_n$ and $d \in \bZ_4$, let $\varphi_{c, d} \in {\rm Sym} (X)$ be given by
\begin{equation*}
\varphi_{c, d} (j) := c + (-1)^d j, \qquad \varphi_{c, d} (w_l) := w_{l + d}, \qquad \text{for all} \,\, j \in \bZ_n, \,\, l \in \bZ_4.
\end{equation*}
Then $\varphi_{c, d} \circ \varphi_{c', d'} = \varphi_{c + (-1)^d c', \, d + d'}$, so the $4n$ bijections $\varphi_{c, d}$ form a subgroup $\Gamma$ of ${\rm Sym} (X)$. We have $r_k = \varphi_{2k, 1}$ and $r_{w_l} = \varphi_{2 (-1)^l, 0}$, for all $k$ and $l$; since $2$ is invertible in $\bZ_n$, these elements generate $\Gamma$, and therefore $\Gamma = {\rm Inn} (X) \subseteq {\rm Aut} (X)$. Moreover, $\Gamma \cong \Dic_n$: the elements $\alpha := \varphi_{1, 2}$ and $\beta := \varphi_{0, 1}$ satisfy
\begin{equation*}
\alpha^{2n} = {\rm Id}_X, \qquad \alpha^n = \varphi_{0, 2} = \beta^2, \qquad \beta \, \alpha \, \beta^{-1} = \varphi_{-1, 2} = \alpha^{-1},
\end{equation*}
since $n$ is odd, and they generate $\Gamma$, since $\alpha^{n + 1} = \varphi_{1, 0}$. Hence $a \mapsto \alpha$, $b \mapsto \beta$ defines a surjective morphism of groups $\Dic_n \to \Gamma$, which is an isomorphism, as both groups have $4n$ elements.

Conversely, let $\varphi \in {\rm Aut} (X)$. By \equref{autcond}, $r_x$ and $r_{\varphi (x)}$ have the same order, for all $x \in X$. Since $r_k$ has order $4$, for all $k \in \bZ_n$, while $r_{w_l}$ has order $n$, which is odd, we obtain $\varphi (\bZ_n) = \bZ_n$ and $\varphi (W) = W$. Let $\lambda$ and $\mu$ be the restrictions of $\varphi$ to $\bZ_n$ and $W$. Restricting to $W$ the condition \equref{autcond} written for $y = 0$, we obtain $\mu \circ \sigma \circ \mu^{-1} = \sigma$; as the centralizer of the $4$-cycle $\sigma$ in ${\rm Sym} (W)$ is $\langle \sigma \rangle$, we have $\mu = \sigma^d$, for some $d \in \bZ_4$. Let $\varepsilon := (-1)^d$. Restricting to $\bZ_n$ the condition \equref{autcond} written for $y = w_0$, and using $\varphi (w_0) = w_d$, we obtain $\lambda \circ t^2 \circ \lambda^{-1} = t^{2 \varepsilon}$, i.e.
\begin{equation*}
\lambda (j + 2) = \lambda (j) + 2 \varepsilon, \qquad \text{for all} \,\, j \in \bZ_n.
\end{equation*}
Since $n$ is odd, any $j \in \bZ_n$ is of the form $j = 2m$, with $m \geq 0$, and by induction $\lambda (j) = \lambda (0) + 2 m \varepsilon = c + \varepsilon j$, where $c := \lambda (0)$. Hence $\varphi = \varphi_{c, d} \in \Gamma$. Therefore ${\rm Aut} (X) = \Gamma = {\rm Inn} (X) \cong \Dic_n$, and the last statement follows from \coref{dicyclic}.
\end{proof}

\begin{remark}\relabel{dihedralaug}
The quandles of \prref{commuting}, \prref{dihedral} and \prref{dicyclic} are particular cases of the quandle structures on the disjoint union of two quandles constructed in \cite[Proposition 9.2]{BNS}; their automorphism groups are not considered there.
\end{remark}

The group $SL (2, \, 3)$ also has a unique involution, and its Sylow $2$-subgroup is the quaternion group $Q_8$. Nevertheless, it is the automorphism group of a quandle with $8$ elements, namely of a subquandle of the symplectic quandle on $\bF_3^2$ \cite[Example 6.12]{BES}, \cite{NavasNelson}.

\begin{proposition}\prlabel{SL23}
Let $\bF_3$ be the field with three elements, $X := \bF_3^2 \setminus \{0\}$, and let $\omega (x, \, y) := x_1 y_2 - x_2 y_1$, for all $x = (x_1, \, x_2)^t$, $y = (y_1, \, y_2)^t \in \bF_3^2$. Then $X$ is a quandle with $8$ elements with respect to the operation
\begin{equation*}
x \triangleleft y := x + \omega (x, \, y) \, y, \qquad \text{for all} \,\, x, \, y \in X,
\end{equation*}
and ${\rm Aut} (X, \, \triangleleft) = {\rm Inn} (X, \, \triangleleft) \cong SL (2, \, 3)$.
\end{proposition}

\begin{proof}
Let $G := SL (2, \, 3)$. For $y \in X$, the right translation $r_y$ is the restriction to $X$ of the map $t_y \colon \bF_3^2 \to \bF_3^2$, $t_y (x) := x + \omega (x, \, y) \, y$; thus $r_y$ is the action on $X$ of an element of $G$, and $r_y (y) = y$. Since $\omega (g x, \, g y) = \det (g) \, \omega (x, \, y) = \omega (x, \, y)$, we have
\begin{equation*}
g \, (x \triangleleft y) = g x \triangleleft g y, \qquad \text{for all} \,\, g \in G, \,\, x, \, y \in X,
\end{equation*}
i.e. $G$, acting on $X$ by matrix multiplication, is a subgroup of ${\rm Aut} (X, \, \triangleleft)$. Taking $g = t_z$, we obtain that $(X, \, \triangleleft)$ is a quandle with $8$ elements. Moreover, ${\rm Inn} (X) = G$, since $G$ is generated by the elementary matrices, which are powers of $t_{e_1} = \bigl( \begin{smallmatrix} 1 & -1 \\ 0 & 1 \end{smallmatrix} \bigr)$ and $t_{e_2} = \bigl( \begin{smallmatrix} 1 & 0 \\ 1 & 1 \end{smallmatrix} \bigr)$, where $e_1 := (1, \, 0)^t$ and $e_2 := (0, \, 1)^t$.

The group $G$ acts transitively on $X$, and the stabilizer of $e_1$ in $G$ is the group $U := \langle u \rangle$ of order $3$, where $u := t_{e_1}$. Hence $|{\rm Aut} (X)| = 8 \, |{\rm Aut} (X)_{e_1}|$, and it is enough to show that ${\rm Aut} (X)_{e_1} = U$. Let $\varphi \in {\rm Aut} (X)$ with $\varphi (e_1) = e_1$. For any $y \in X$, we have $r_{-y} = r_y$, and the fixed points of $r_y$ are $y$ and $-y$. By \equref{autcond}, $r_{\varphi (-y)} = \varphi \circ r_{-y} \circ \varphi^{-1} = \varphi \circ r_y \circ \varphi^{-1} = r_{\varphi (y)}$; comparing the fixed points, $\varphi (-y) = - \varphi (y)$, as $\varphi$ is injective. Moreover, by \equref{autcond} written for $y = e_1$, $\varphi$ commutes with $u$, which is given by $u (x) = x - x_2 e_1$. Thus $u$ fixes $\pm e_1$ and permutes cyclically each of the sets
\begin{equation*}
O_+ := \{ x \in X \, | \, x_2 = 1 \} \qquad \text{and} \qquad O_- := \{ x \in X \, | \, x_2 = -1 \} = - O_+.
\end{equation*}
Since $\varphi$ fixes $\pm e_1$ and commutes with $u$, it maps $O_+$ onto $O_+$ or onto $O_-$. In the first case, $\varphi (e_2) = u^k (e_2)$, for some $k$; as $O_+$ is the $u$-orbit of $e_2$ and both $\varphi$ and $u^k$ commute with $u$ and with $x \mapsto -x$, we obtain $\varphi = u^k \in U$. In the second case, $\varphi (e_2) = - u^k (e_2)$, for some $k$, and the same argument shows that $\psi := u^{-k} \circ \varphi \in {\rm Aut} (X)$ is given by $\psi (x) = - x$, for $x \in O_+ \cup O_-$, and $\psi (\pm e_1) = \pm e_1$. This is not possible: $e_1 \triangleleft e_2 = e_1 + e_2 \in O_+$, hence
\begin{equation*}
\psi (e_1 \triangleleft e_2) = - e_1 - e_2 \neq e_1 + e_2 = e_1 \triangleleft (- e_2) = \psi (e_1) \triangleleft \psi (e_2).
\end{equation*}
Therefore ${\rm Aut} (X)_{e_1} = U$, so $|{\rm Aut} (X)| = 24 = |G|$ and ${\rm Aut} (X) = G = {\rm Inn} (X)$.
\end{proof}

\subsection*{Conjugation quandles and alternating groups}\sselabel{conj}
Let $G$ be a group and $C \subseteq G$ a union of conjugacy classes of $G$. Then $C$ is a quandle with respect to the operation $x \triangleleft y := y x y^{-1}$; it is a subquandle of the conjugation quandle of $G$ \cite[Example 6.17]{BES}. The following result is a variant, for subquandles, of the description of the automorphism group of the conjugation quandle of a group with trivial center \cite[Corollary 4.4]{BNS}.

\begin{proposition}\prlabel{conj}
Let $G$ be a group with $Z (G) = 1$ and $C \subseteq G$ a union of conjugacy classes which generates $G$. Then the map
\begin{equation*}
\bigl\{ \theta \in {\rm Aut} (G) \, \bigl| \, \theta (C) = C \bigr\} \to {\rm Aut} (C, \, \triangleleft), \qquad \theta \mapsto \theta_{|C},
\end{equation*}
is an isomorphism of groups. In particular, ${\rm Aut} (C, \, \triangleleft) = {\rm Inn} (C, \, \triangleleft) \cong G$ if and only if every automorphism of $G$ which preserves $C$ is inner.
\end{proposition}

\begin{proof}
If $\theta \in {\rm Aut} (G)$ and $\theta (C) = C$, then $\theta_{|C}$ is an automorphism of $(C, \, \triangleleft)$, and $\theta \mapsto \theta_{|C}$ is an injective morphism of groups, since $C$ generates $G$. It remains to prove that it is surjective. Consider the morphism of groups
\begin{equation*}
G \to {\rm Inn} (C), \qquad g \mapsto \kappa_{g|C}.
\end{equation*}
It is surjective, since $r_y = \kappa_{y|C}$, for all $y \in C$, and $C$ generates $G$; it is injective, since its kernel is $C_G (C) = Z (G) = 1$. Let $\varphi \in {\rm Aut} (C, \, \triangleleft)$. By \equref{autcond}, the conjugation by $\varphi$ maps ${\rm Inn} (C)$ onto itself; via the above isomorphism, it induces an automorphism $\theta$ of $G$ such that
\begin{equation*}
\kappa_{\theta (g)|C} = \varphi \circ \kappa_{g|C} \circ \varphi^{-1}, \qquad \text{for all} \,\, g \in G.
\end{equation*}
For $c \in C$, using \equref{autcond} once more, we obtain
\begin{equation*}
\kappa_{\theta (c)|C} = \varphi \circ r_c \circ \varphi^{-1} = r_{\varphi (c)} = \kappa_{\varphi (c)|C},
\end{equation*}
hence $\theta (c) = \varphi (c)$. Thus $\theta (C) = C$ and $\varphi = \theta_{|C}$. The last statement follows, since the inner automorphisms of $G$ preserve $C$, and their restrictions to $C$ are precisely the elements of ${\rm Inn} (C, \, \triangleleft)$.
\end{proof}

We apply \prref{conj} to the alternating groups. Recall that $Z (A_n) = 1$, for all $n \geq 4$, and that every automorphism of $A_n$ is the conjugation by an element of $S_n$, for all $n \geq 4$, $n \neq 6$ \cite[Section 8.2]{DixonMortimer}.

\begin{proposition}\prlabel{alternating}
Let $n \geq 4$ and let $C \subseteq A_n$ be:
\begin{enumerate}[(i)]
\item the conjugacy class in $A_n$ of the $n$-cycle $(1 \,\, 2 \, \cdots \, n)$, if $n$ is odd;
\item the conjugacy class in $A_n$ of the $(n-1)$-cycle $(1 \,\, 2 \, \cdots \, n-1)$, if $n$ is even and $n \neq 6$;
\item the union of the conjugacy classes in $A_6$ of $(1 \,\, 2 \,\, 3)$ and $(1 \,\, 2 \,\, 3 \,\, 4 \,\, 5)$, if $n = 6$.
\end{enumerate}
Then ${\rm Aut} (C, \, \triangleleft) \cong A_n$. The quandle $C$ has $(n-1)!/2$ elements in case (i), $n \, (n-2)!/2$ elements in case (ii), and $112$ elements in case (iii).
\end{proposition}

\begin{proof}
We start with a well known fact. Let $g \in A_n$ be an $n$-cycle, if $n$ is odd, or an $(n-1)$-cycle, if $n$ is even. The conjugacy class of $g$ in $S_n$ has $(n-1)!$, respectively $n \, (n-2)!$ elements, hence $C_{S_n} (g) = \langle g \rangle \leq A_n$. If $\sigma \in S_n$ is an odd permutation, then $\sigma g \sigma^{-1}$ is not conjugate to $g$ in $A_n$: otherwise, $\sigma g \sigma^{-1} = h g h^{-1}$, for some $h \in A_n$, and $h^{-1} \sigma \in C_{S_n} (g) \leq A_n$, a contradiction. Thus the conjugacy class of $g$ in $S_n$ is the union of two conjugacy classes of $A_n$ with the same number of elements, which are interchanged by the conjugation with any odd permutation.

This proves the statement on the number of elements of $C$ in the cases (i) and (ii). In the case (iii), the conjugacy class of $(1 \,\, 2 \,\, 3)$ in $A_6$ is the set $T$ of all the $40$ cycles of length $3$, since $(1 \,\, 2 \,\, 3)$ commutes with the odd permutation $(4 \,\, 5)$, and the conjugacy class $C'$ of $(1 \,\, 2 \,\, 3 \,\, 4 \,\, 5)$ in $A_6$ has $144 / 2 = 72$ elements; hence $|C| = 112$.

The subgroup of $A_n$ generated by $C$ is normal and non-trivial, so it is equal to $A_n$: this is clear for $n \geq 5$, when $A_n$ is simple, while for $n = 4$ the normal subgroups of $A_4$ are $1$, the Klein group and $A_4$, and $C$ consists of elements of order $3$. By \prref{conj}, it is enough to prove that every automorphism $\theta$ of $A_n$ such that $\theta (C) = C$ is inner.

If $n \neq 6$, then $\theta$ is the conjugation by some $\sigma \in S_n$, and $\sigma$ is even, since the conjugation by an odd permutation maps $C$ onto a different conjugacy class of $A_n$. Hence $\theta$ is inner.

Let now $n = 6$, so that $C = T \sqcup C'$. Since $\theta$ preserves the orders of the elements, we have $\theta (T) = T$ and $\theta (C') = C'$. We show that $\theta$ is the conjugation by a permutation. For $i \in \{1, \ldots, 6\}$, let $M_i \cong A_5$ be the stabilizer of $i$ in $A_6$, and let $L := \theta (M_i)$. Then $L \cong A_5$ and $L$ contains cycles of length $3$, since $M_i$ does and $\theta (T) = T$. The orbits of $L$ on $\{1, \ldots, 6\}$ have $1$, $5$ or $6$ elements, since $A_5$ has no subgroups of index $2$, $3$ or $4$. If $L$ were transitive, then a cycle of length $3$ of $L$, which fixes three points, would belong to the stabilizer in $L$ of one of these points; but this stabilizer has order $60 / 6 = 10$, a contradiction. Hence $L$ fixes a point $j$, and $L = M_j$, as $|L| = |M_j|$. Since $\theta$ is bijective, we obtain a permutation $\pi \in S_6$ such that $\theta (M_i) = M_{\pi (i)}$, for all $i$. Let $\theta' := \kappa_{\pi}^{-1} \circ \theta$, where $\kappa_\pi$ denotes the conjugation by $\pi$, restricted to $A_6$; then $\theta' (M_i) = M_i$, for all $i$. Since $g M_i g^{-1} = M_{g (i)}$, for all $g \in A_6$, we obtain
\begin{equation*}
M_{\theta' (g) (i)} = \theta' (g) \, M_i \, \theta' (g)^{-1} = \theta' (g \, M_i \, g^{-1}) = \theta' (M_{g (i)}) = M_{g (i)},
\end{equation*}
hence $\theta' (g) (i) = g (i)$, for all $i$, i.e. $\theta' (g) = g$. Thus $\theta = \kappa_\pi$ and, as above, $\pi$ is even, since $\theta (C') = C'$. Hence $\theta$ is inner, and the proof is finished.
\end{proof}

\begin{corollary}\colabel{alternating}
Every alternating group $A_n$ and every symmetric group $S_n$ is isomorphic to the automorphism group of a finite quandle.
\end{corollary}

\begin{proof}
The symmetric group $S_n$ is the automorphism group of the trivial quandle with $n$ elements. The groups $A_1$ and $A_2$ are trivial, $A_3 \cong C_3$ is covered by \coref{abelian}, and for $n \geq 4$ we apply \prref{alternating}.
\end{proof}

%%%%%%%%%%%%%%%%%%%%%%%%%%%%%%%%%%%%%%%%%%%%%%%%%%%%%%%%%%%%%%%%%%%%%%%%%%%%%
\section{Concluding remarks and open questions}\selabel{questions}
We have shown that, unlike the category of all set-theoretic solutions of the Yang--Baxter equation \cite{MilAut}, the categories of racks and of quandles are neither universal nor finitely universal. This raises the following natural problem:

\textbf{Question 1.} \emph{Which finite groups are represented by finite racks, respectively by finite quandles?}

\thref{criterion} only gives a sufficient condition for a group not to be isomorphic to the automorphism group of a rack. Since the condition is empty for groups with trivial center, the following two particular cases of Question~1 may also be of interest:

\textbf{Question 2.} \emph{Is every finite group with trivial center the automorphism group of a finite rack, or of a finite quandle?} 

After this paper was written, A. Saki \cite{Saki} answered Question 2 in the negative: he proved that the smallest group with trivial center which is not the automorphism group of any rack has order $72$, and that every group with trivial center of smaller order is the automorphism group of a finite quandle.

\textbf{Question 3.} \emph{Is every finite non-abelian simple group the automorphism group of a finite quandle?} 

H.C. Jung \cite{Jung} observed that every finite non-abelian simple group whose outer automorphism group has order at most $2$, in particular every sporadic simple group, is the automorphism group of a finite quandle. More recently, he has announced a positive answer to Question 3 \cite{Jung2}.

Finally, it is also natural to ask:

\textbf{Question 4.} \emph{Is there a group which is the automorphism group of a rack, but not of a quandle?} 

A. Saki \cite{Saki2} has recently shown that the answer to Question 4 is negative for finite groups: every finite group which is the automorphism group of a rack is also the automorphism group of a finite quandle. He obtained the same conclusion for several classes of infinite groups. 

\textbf{Acknowledgements.} The author warmly thanks A. Saki \cite{Saki, Saki2} and H.C. Jung \cite{Jung} for promptly sharing their preprints, which address Questions 2, 4 and 3 above, respectively. Claude Opus~5.5 and Fable~5.2 (Anthropic) were used throughout the preparation of this paper: to find references, to carry out the computer verifications, to explore and develop constructions and proofs, and for drafting, proofreading and improving the author's English. All statements, proofs and computational results were checked by the author, who takes full responsibility for them.

\textbf{Conflict of interest statement.} The author declares no conflict of interest.

\textbf{Data availability statement.} Data sharing is not applicable to this article as no datasets were generated or analysed during the current study.

\newcommand{\Addresses}{{%
  \bigskip
  \footnotesize
  \textsc{University of Bucharest, Faculty of Mathematics and Computer Science}
  \par\nopagebreak
  \textsc{Str. Academiei 14, RO-010014 Bucharest 1, Romania}
  \par\nopagebreak
  \textit{E-mail address}: \texttt{gigel.militaru@gmail.com}
}}

\Addresses


\begin{thebibliography}{9}

\bibitem{ACM2}
A.L. Agore, A. Chirvasitu and G. Militaru, \emph{A categorical approach to the set-theoretic Yang--Baxter equation}, arXiv:2610.15347.

\bibitem{acm1}
A.L. Agore, A. Chirvasitu and G. Militaru, \emph{The set-theoretic Yang--Baxter equation, Kimura semigroups and functional graphs}, Res. Math. Sci. \textbf{12} (2025), Paper No. 34.

\bibitem{AG}
N. Andruskiewitsch and M. Gra\~na, \emph{From racks to pointed Hopf algebras}, Adv. Math. \textbf{178} (2003), 177--243.

\bibitem{Babai1981}
L. Babai, \emph{On the abstract group of automorphisms}, in: Combinatorics (Swansea, 1981), London Math. Soc. Lecture Note Ser. 52, Cambridge University Press, Cambridge, 1981, pp. 1--40.

\bibitem{Babai1995}
L. Babai, \emph{Automorphism groups, isomorphism, reconstruction}, in: Handbook of Combinatorics, Vol. 2, Elsevier, Amsterdam, 1995, pp. 1447--1540.

\bibitem{bai_guo}
C. Bai, L. Guo, Y. Sheng and R. Tang, \emph{Post-groups, (Lie-)Butcher groups and the Yang--Baxter equation}, Math. Ann. \textbf{388} (2024), 3127--3167.

\bibitem{BDS}
V.G. Bardakov, P. Dey and M. Singh, \emph{Automorphism groups of quandles arising from groups}, Monatsh. Math. \textbf{184} (2017), 519--530.

\bibitem{BES}
V.G. Bardakov, M. Elhamdadi and M. Singh, \emph{Algebra of the Yang--Baxter equation. Skew braces, quandles, and cohomology}, Springer Monographs in Mathematics, Springer, to appear.

\bibitem{BNS}
V.G. Bardakov, T.R. Nasybullov and M. Singh, \emph{Automorphism groups of quandles and related groups}, Monatsh. Math. \textbf{189} (2019), 1--21.

\bibitem{BardakovSangare}
V.G. Bardakov and B. Sangare, \emph{Constructions and automorphisms of quandles}, \newline arXiv:2610.18676.

\bibitem{BardakovSingh}
V.G. Bardakov and M. Singh, \emph{Quandle cohomology, extensions and automorphisms}, J. Algebra \textbf{585} (2021), 558--591.

\bibitem{BCHMST}
A. Bishop, C. Cyr, J. Hutchens, C. May, N. Schwartz and B. Turner, \emph{On involutions and generalized symmetric spaces of dicyclic groups}, arXiv:1310.0121.

\bibitem{Brieskorn}
E. Brieskorn, \emph{Automorphic sets and braids and singularities}, in: Braids (Santa Cruz, CA, 1986), Contemp. Math. \textbf{78}, Amer. Math. Soc., Providence, RI, 1988, pp. 45--115.

\bibitem{Cazet}
N. Cazet, \emph{Quandles with one non-trivial column}, J. Algebra Appl. \textbf{24} (2025), 2550201, 17 pp.

\bibitem{Conrad}
K. Conrad, \emph{Generalized quaternions}, expository note, \url{https://kconrad.math.uconn.edu/blurbs/grouptheory/genquat.pdf}.

\bibitem{deGroot59}
J. de Groot, \emph{Groups represented by homeomorphism groups}, Math. Ann. \textbf{138} (1959), 80--102.

\bibitem{DixonMortimer}
J.D. Dixon and B. Mortimer, \emph{Permutation groups}, Graduate Texts in Mathematics 163, Springer-Verlag, New York, 1996.

\bibitem{EMR}
M. Elhamdadi, J. Macquarrie and R. Restrepo, \emph{Automorphism groups of quandles}, J. Algebra Appl. \textbf{11} (2012), 1250008, 9 pp.

\bibitem{ElhamdadiNelson}
M. Elhamdadi and S. Nelson, \emph{Quandles. An introduction to the algebra of knots}, Student Mathematical Library 74, American Mathematical Society, Providence, RI, 2015.

\bibitem{etingof}
P. Etingof, T. Schedler and A. Soloviev, \emph{Set-theoretical solutions to the quantum Yang--Baxter equation}, Duke Math. J. \textbf{100} (1999), 169--209.

\bibitem{FennRourke}
R. Fenn and C. Rourke, \emph{Racks and links in codimension two}, J. Knot Theory Ramifications \textbf{1} (1992), 343--406.

\bibitem{FNT}
A. Ferman, T. Nowik and M. Teicher, \emph{On the structure and automorphism group of finite Alexander quandles}, J. Knot Theory Ramifications \textbf{20} (2011), 463--468.

\bibitem{Fritz}
T. Fritz, \emph{Self-distributive structures in physics}, arXiv:2403.14458.

\bibitem{Frucht39}
R. Frucht, \emph{Herstellung von Graphen mit vorgegebener abstrakter Gruppe}, Compositio Math. \textbf{6} (1939), 239--250.

\bibitem{GuarnieriVendramin}
L. Guarnieri and L. Vendramin, \emph{Skew braces and the Yang--Baxter equation}, Math. Comp. \textbf{86} (2017), 2519--2534.

\bibitem{HoNelson}
B. Ho and S. Nelson, \emph{Matrices and finite quandles}, Homology Homotopy Appl. \textbf{7} (2005), 197--208.

\bibitem{Hou}
X.D. Hou, \emph{Automorphism groups of Alexander quandles}, J. Algebra \textbf{344} (2011), 373--385.

\bibitem{Joyce82}
D. Joyce, \emph{A classifying invariant of knots, the knot quandle}, J. Pure Appl. Algebra \textbf{23} (1982), 37--65.

\bibitem{Jung}
H.C. Jung, \emph{Conjugation quandles of Frobenius groups and class stabilizer tests}, Zenodo, doi:10.5281/zenodo.24749567.

\bibitem{Jung2}
H.C. Jung, \emph{Every finite nonabelian simple group is the automorphism group of a finite quandle}, Zenodo, 2026, doi:10.5281/zenodo.24894482.

\bibitem{Kon}
D. K\H{o}nig, \emph{Theorie der endlichen und unendlichen Graphen}, Akademische Verlagsgesellschaft, Leipzig, 1936.

\bibitem{LuYZ}
J.-H. Lu, M. Yan and Y.-C. Zhu, \emph{On the set-theoretical Yang--Baxter equation}, Duke Math. J. \textbf{104} (2000), 1--18.

\bibitem{Macquarrie}
J. Macquarrie, \emph{Automorphism groups of quandles}, Master's thesis, University of South Florida, 2011.

\bibitem{Matveev}
S.V. Matveev, \emph{Distributive groupoids in knot theory}, Mat. Sb. (N.S.) \textbf{119(161)} (1982), 78--88 (in Russian); English transl. in Math. USSR-Sb. \textbf{47} (1984), 73--83.

\bibitem{MilAut}
G. Militaru, \emph{Every group is the automorphism group of a set-theoretic solution of the Yang--Baxter equation}, arXiv:2610.39228.

\bibitem{MilBIP}
G. Militaru, \emph{Bipartite solutions of the set-theoretic Yang--Baxter equation}, arXiv:2610.30845.

\bibitem{MilCentr}
G. Militaru, \emph{Centralizers of maps as automorphism groups of Yang--Baxter solutions}, \newline arXiv:2611.03380.

\bibitem{NavasNelson}
E.A. Navas and S. Nelson, \emph{On symplectic quandles}, Osaka J. Math. \textbf{45} (2008), 973--985.

\bibitem{PultrTrnkova80}
A. Pultr and V. Trnkov\'a, \emph{Combinatorial, algebraic and topological representations of groups, semigroups and categories}, North-Holland Mathematical Library 22, North-Holland, Amsterdam--New York, 1980.

\bibitem{DJSR}
D.J.S. Robinson, \emph{A course in the theory of groups}, Second edition, Graduate Texts in Mathematics 80, Springer-Verlag, New York, 1996.

\bibitem{Roman}
S. Roman, \emph{Fundamentals of group theory. An advanced approach}, Birkh\"auser/Springer, New York, 2012.

\bibitem{Sabidussi60}
G. Sabidussi, \emph{Graphs with given infinite group}, Monatsh. Math. \textbf{64} (1960), 64--67.

\bibitem{Saki}
A. Saki, \emph{The smallest centerless group that is not the automorphism group of a rack}, arXiv:2611.35041.

\bibitem{Saki2}
A. Saki, \emph{Full automorphism groups of racks and quandles}, Zenodo, doi:10.5281/zenodo.24964001. 

\bibitem{SalixWood}
Q.J.M. Salix and P.P. Wood, \emph{More automorphism groups of quandles}, arXiv:2510.26673.

\bibitem{Sangare}
B. Sangare, \emph{Automorphisms and antiautomorphisms of quandles}, arXiv:2602.03080.

\bibitem{smo_ven}
A. Smoktunowicz and L. Vendramin, \emph{On skew braces (with an appendix by N. Byott and L. Vendramin)}, J. Comb. Algebra \textbf{2} (2018), 47--86.

\bibitem{VojtechovskyYang}
P. Vojt\v{e}chovsk\'y and S.Y. Yang, \emph{Enumeration of racks and quandles up to isomorphism}, Math. Comp. \textbf{88} (2019), 2523--2540.

\end{thebibliography}
\end{document}